\documentclass[11pt,a4paper,reqno]{amsart}
\usepackage[a4paper]{geometry}
\usepackage{float}
\usepackage[usenames,dvipsnames]{xcolor}
\usepackage{subfigure}

\usepackage[colorlinks, linkcolor=blue,anchorcolor=Periwinkle,
   citecolor=red,urlcolor=Emerald]{hyperref}
\usepackage{amsmath}
\usepackage{amssymb}
\usepackage{latexsym}
\usepackage{bm}
\usepackage{bookmark}
\usepackage{enumitem}
\usepackage{array}
\usepackage{graphicx}
\usepackage[bottom]{footmisc}
\usepackage{transparent}
\usepackage{tikz}
\usetikzlibrary{matrix}
\usepackage{url}

\usetikzlibrary{decorations.markings,cd}
\usetikzlibrary{arrows}
\usetikzlibrary{decorations.pathreplacing,decorations.pathmorphing,shadings,fadings,calc}
\usepackage{extarrows,stmaryrd}
\usepackage{mathabx}
\usepackage[all]{xy}
\usepackage{mathrsfs}
\usepackage[frak=esstix]{mathalfa}

\usepackage{cleveref}
\crefname{proposition}{Proposition}{Propositions}
\crefname{lemma}{Lemma}{Lemmas}
\crefname{theorem}{Theorem}{Theorems}
\crefname{corollary}{Corollary}{Corollaries}
\crefname{conjecture}{Conjecture}{Conjectures}
\crefname{definition}{Definition}{Definitions}
\crefname{remark}{Remark}{Remarks}
\crefname{equation}{}{}
\crefname{section}{Section}{Sections}
\crefname{subsection}{Subsection}{Subsections}

\usetikzlibrary{matrix,positioning,decorations.markings,arrows,decorations.pathmorphing,
backgrounds,fit,positioning,shapes.symbols,chains,shadings,fadings,calc}

\tikzset{->-/.style={decoration={markings, mark=at position #1 with
		{\arrow{>}}},postaction={decorate}}}
\tikzset{-<-/.style={decoration={markings, mark=at position #1 with
		{\arrow{<}}},postaction={decorate}}}

\theoremstyle{plain}
\newtheorem{theorem}{Theorem}[section]

\newtheorem{lemma}[theorem]{Lemma}
\newtheorem{corollary}[theorem]{Corollary}
\newtheorem{proposition}[theorem]{Proposition}
\newtheorem{conjecture}[theorem]{Conjecture}
\theoremstyle{definition}
\newtheorem{definition}[theorem]{Definition}

\newtheorem{remark}[theorem]{Remark}

\numberwithin{equation}{section}

\newcommand{\D}{\mathcal D}
\newcommand{\C}{\mathbb C}
\newcommand{\R}{\mathbb R}
\newcommand{\Z}{\mathbb Z}

\newcommand{\ToSt}{\operatorname{ToSt}}
\newcommand{\Stab}{\operatorname{Stab}}
\newcommand{\Stgon}{\operatorname{Stgon}}
\newcommand{\gldim}{\operatorname{gldim}}
\newcommand{\GD}{\operatorname{GD}}
\newcommand{\Hom}{\operatorname{Hom}}
\newcommand{\Ext}{\operatorname{Ext}}

\newcommand{\Aut}{\operatorname{Aut}}
\newcommand{\Ind}{\operatorname{Ind}}
\newcommand{\id}{\mathrm{id}}
\newcommand{\e}{\mathrm e}
\newcommand{\ii}{\mathrm i}
\newcommand{\dd}{\,\mathrm d}
\newcommand{\norm}[1]{\lVert #1\rVert}

\title[Balancing Flows on Total Stability Conditions]
{Balancing flows on total stability conditions for Dynkin quivers}

\author{Yu-Wei Fan}
\address{ Y. Fan: Center for Mathematics and Interdisciplinary Sciences, Fudan University, Shanghai 200433, China \& Shanghai Institute for Mathematics and Interdisciplinary Sciences (SIMIS), Shanghai 200433, China}
\email{yuweifanx@gmail.com}

\author{Zhe Han}
\address{Z. Han: School of Mathematics and Statistics, Henan University, Kaifeng 475004, China.}
\email{hanzhe@henu.edu.cn}

\author{Yu Qiu}
\address{Y. Qiu: Yau Mathematical Sciences Center and Department of Mathematical Sciences, Tsinghua University, 100084 Beijing, China.
    \&
Beijing Institute of Mathematical Sciences and Applications, Yanqi Lake, Beijing, China}
\email{yu.qiu@bath.edu}

\author{Dongjian Wu}
\address{D. Wu: Shanghai Institute for Mathematics and Interdisciplinary Sciences (SIMIS), Shanghai 200433, China \& Research Institute of Intelligent Complex Systems, Fudan University, Shanghai 200433, China}
\email{wdj@simis.cn}

\author{Xiaoting Zhang}
\address{X. Zhang: Beijing Advanced Innovation Center for Imaging Theory and Technology, Academy for Multidisciplinary Studies, Capital Normal University, Beijing 100048, China}
\email{xiaoting.zhang09@hotmail.com}

\author{Zhanwei Zhang}
\address{Z. Zhang: Qiuzhen College, Tsinghua University, Beijing 100084, China}
\email{zw-zhang23@mails.tsinghua.edu.cn}

\date{\today}
\dedicatory{Dedicated to Alastair King on the occasion of his sixty-fifth birthday}

\begin{document}

\begin{abstract}
Let \(Q\) be a Dynkin quiver and \(\ToSt(Q)\) the space of total
stability conditions on its bounded derived category.
We introduce a balancing equation of dissipative nature
\[
  \dot Z_t=-\e^{-\ii\pi\gldim(\sigma_t)}Z_t\circ\tau-Z_t
\]
and  show that it defines a semiflow on \(\ToSt(Q)\).
	Outside the Gepner orbit, the global dimension decreases strictly and
	the normalized central charges converge exponentially fast.
	The flow extends continuously at infinite time to a strong deformation
	retraction of \(\ToSt(Q)\) onto the Gepner orbit. This induces a strong
	deformation retraction of \(\ToSt(Q)/\C\) onto the Gepner point.
	In type \(A\), the balancing flow canonically deforms every strictly convex
	polygon into a regular polygon with the same number of sides. 
\end{abstract}

\maketitle

\tableofcontents \addtocontents{toc}{\setcounter{tocdepth}{1}}
\setlength\parindent{0pt}
\setlength{\parskip}{5pt}

\section{Introduction}
\subsection{Stability conditions}

Stability conditions on triangulated categories were introduced by Bridgeland~\cite{Bri} as a mathematical axiomatisation of Douglas's \(\Pi\)-stability for D-branes in string theory~\cite{Dou}. Since then, they have become a fundamental structure connecting several areas of mathematics. On the one hand, they provide a natural framework for Donaldson--Thomas theory and wall-crossing~\cite{KS}, with deep connections to cluster algebras and quiver representations~\cite{BR,KQ}. On the other hand, they are closely related to the geometry of flat surfaces, providing a categorification of quadratic differentials~\cite{BS,HKK}, and have applications to the topology and derived symmetries of K3 categories~\cite{BB,HMS}. For notable recent advances, see \cite{LMPSZ} and references therein.
We are especially interested in the global topology of the space of stability conditions \(\Stab(\mathcal D)\), which carries a natural complex manifold structure and is related to hyperplane arrangements and the \(K(\pi,1)\) conjecture, cf. \cite{QW}.

\paragraph{\textbf{Total stability}}
A stability condition is called \emph{totally stable} if every indecomposable object of the category is stable. The subspace of total stability conditions in \(\Stab(\mathcal D)\) is denoted by \(\ToSt(\mathcal D)\). The simplest instructive example is the bounded derived category \(\D^b(Q)\) for a quiver \(Q\) of type A. In this case, total stability conditions are exactly given by convex polygons. Qiu and Zhang~\cite{QZ} generalized this picture to all Dynkin quivers, providing a complete geometric classification: every total stability condition on a Dynkin category corresponds to a stable Coxeter polygon of the corresponding type (cf. \cref{sec:polygons}).
This paper is a continuation of the project initiated in \cite{QZ}, motivated by the study of total stability with applications to Reineke's conjecture, cf.\cite[Section~7.4]{Qiu1} and  \cite{CQZ}.

\subsection{The global dimension}

For a finite-dimensional algebra \(A\), its classical global dimension is the
supremum of the degrees \(n\) for which \(\Ext^n_A(M,N)\ne0\)
for some finite-dimensional modules \(M,N\). This supremum can be infinite.

In a parallel development, \cite{IQ} introduced the notion of \(q\)-stability conditions as a deformation of Bridgeland stability conditions. Alongside this work, \cite{Qiu2} introduced a real-valued \emph{global dimension function} \(\gldim\) for slicings and stability conditions, which measures phase differences of semistable objects connected by nonzero morphisms. On \(D^b(\operatorname{mod} A)\), if the standard heart \(\operatorname{mod} A\) lies in one slice, this function recovers the classical global dimension of \(A\)~\cite[Section~3.1]{Qiu2}.
The global dimension of a triangulated category can be defined as
\[
    \mathrm{GD}(\D):=
        \inf_{\sigma\in\Stab(\D)} \gldim(\sigma).
\]
A fundamental characterization in \cite{Qiu3} states that a stability condition is totally stable if and only if \(\gldim < 1\).
Moreover, the non-emptiness of \(\ToSt(\mathcal D)\) is equivalent to \(\mathcal D\) being of Dynkin type---a stability version of Gabriel's result that characterizes representation finite quivers. In other words, Dynkin categories are the only triangulated categories with global dimension \(\mathrm{GD}\) less than one~\cite{Qiu1}.
More precisely, one has \(\mathrm{GD}(\D^b(Q))=1-2/h\) for \(h\) the Coxeter number of \(Q\), and up to the \(\C\)-action (rotation and scaling), there is precisely one stability condition \(\sigma_G\), constructed in the ADE case by Kajiura, Saito and Takahashi~\cite{KST} and characterized by a Gepner equation in the sense of Toda~\cite{Tod14}, whose \(\gldim\) reaches this minimum (see \cref{thm:angle}). We call \(\C\cdot\sigma_G\) the
	\emph{Gepner orbit} and its image \([\sigma_G]\)
	in \(\ToSt(Q)/\C\) the \emph{Gepner point}. The infimum defining \(\mathrm{GD}\) is attained on the Gepner orbit, which lies in \(\ToSt(Q)\); outside \(\ToSt(Q)\) the value of \(\gldim\) is at least~\(1\).

\subsection{Contractibility of stability spaces}

A long-standing folklore conjecture asserts that the space of Bridgeland stability conditions \(\Stab(\mathcal D)\) is contractible in general. This has been confirmed in a number of cases, at least for principal components. For instance, \cite{QW} proved the contractibility of the stability space for finite-type components, which in particular provides a categorical proof of Deligne's classical \(K(\pi,1)\)-result for finite type hyperplane arrangements when taking the categories to be the 2-Calabi-Yau versions of \(\D^b(Q)\). However, a very recent class of counterexamples given in \cite{CHQY} shows that the conjecture fails in full generality. Nevertheless, in many important settings, contractibility is still expected to hold. A more ambitious conjecture of \cite{Qiu3} proposes that the global dimension function \(\gldim\) induces a contractible flow on the stability spaces, cf. \cite{FLLQ}.
In our case, the precise conjecture is the following.

\begin{conjecture}\label{conj:gldim-contract}
Let $Q$ be a Dynkin quiver and $\GD=1-2/h$ be the global dimension of $\D^b(Q)$.
For any \(\GD \le y \le x < 1\), the subspace \(\gldim^{-1}([\GD, x])\) strongly deformation retracts onto \(\gldim^{-1}([\GD, y])\).
In particular, \(\ToSt(Q)/\C\) contracts to the point \([\sigma_G]\).
\end{conjecture}

\subsection{Balancing flow and main result}

The goal of this paper is to construct an explicit deformation flow on
\(\ToSt(Q)\) that moves every total stability condition toward the Gepner point.
We study the ordinary differential equation
\begin{equation}\label{eq:intro}
	\dot Z_t=\e^{\ii\pi \vartheta_t} Z_t\circ\tau-Z_t,\qquad \vartheta_t:=1-\gldim(\sigma_t).
\end{equation}
Here \(\sigma_t=(Z_t,\mathcal P_t)\) denotes the stability condition at time \(t\), and we write \(\Phi_t(\sigma_0)=\sigma_t\) for the time-\(t\) evolution whenever it is defined.
For an induced Coxeter polygon whose edges are central charges of indecomposable objects in a given \(\tau\)-orbit, the equation compares each edge with the previous
edge after rotation by the smallest exterior angle. Thus the dynamics tends to
equalize the polygonal data; this is the reason for the term \emph{balancing}. The induced semiflow will be called the \emph{balancing flow}.

Our main result is the following.

\begin{theorem}\label{thm:main}
Let \(Q\) be a connected Dynkin quiver of type \(A,D,E\), or a folded
type \(B,C,F,G\) with the fixed-locus convention of \cref{sec:prelim}.
For any \(\sigma_0\in\ToSt(Q)\),
the balancing equation has a unique solution
\(\sigma_t\in\ToSt(Q)\) for all \(t\ge 0\), and these solutions form a continuous
\(\C\)-equivariant semiflow. Moreover:
	\begin{enumerate}
\item \(t\mapsto \gldim(\sigma_t)\) is strictly decreasing along every trajectory that does not start on the Gepner orbit; the Gepner orbit itself is stationary.
	\item In the quotient \(\ToSt(Q)/\C\),
	\[
		[\sigma_t]\longrightarrow [\sigma_G]\qquad t\to\infty,
	\]
	and the convergence of normalized central charges is exponential.
\item The infinite-time extension of the balancing flow is a \(\C\)-equivariant strong deformation retraction of \(\ToSt(Q)\) onto \(\C\cdot\sigma_G\). It descends to a strong deformation retraction of \(\ToSt(Q)/\C\) onto \([\sigma_G]\).
	\end{enumerate}
Consequently, \cref{conj:gldim-contract} holds.
\end{theorem}
\begin{proof}[Proof of the sublevel assertion]
	For \(\GD<y<x<1\), set
	\[
	T_y(\sigma)=\inf\{t\ge0:\gldim(\Phi_t(\sigma))\le y\}.
	\]
	If \(\gldim(\sigma)>y\), convergence to \(\GD\) gives a finite crossing time,
	and strict decrease makes the crossing unique. At times just before and
	after this crossing the values lie on opposite sides of \(y\). Continuous
	dependence gives the same inequalities for nearby initial conditions,
	proving continuity of \(T_y\) there. For \(\gldim(\sigma)=y\), every positive
	time gives a value strictly below \(y\), so nearby hitting times tend to zero.
	On \(\gldim(\sigma)<y\) the hitting time is locally zero.
	Thus \((\sigma,s)\mapsto\Phi_{sT_y(\sigma)}(\sigma)\) is the required
	strong deformation retraction.
	
	If \(y=\GD<x\), uniqueness for the differential equation prevents a
	nonstationary trajectory from reaching the stationary Gepner orbit at finite
	time. Use the continuous infinite-time extension proved in \cref{prop:SDR}
	and restrict it to \(\gldim^{-1}([\GD,x])\). Monotonicity keeps the homotopy in
	this subspace, and the Gepner orbit is fixed throughout. The case \(y=x\)
	uses the identity homotopy. The same infinite-time homotopy on the quotient
	preserves \(\{\gldim<s\}\) for \(\GD<s\le1\) and contracts it to \([\sigma_G]\).
\end{proof}

\begin{remark}
In type \(A_{m-1}\) with \(m\ge 3\), the Gepner point represents the
	similarity class of the regular \(m\)-gon. Under the balancing flow,
	every positively convex \(m\)-gon converges to a regular \(m\)-gon
	as \(t\to\infty\). Unless the initial polygon is regular,
	\(\gldim(\sigma_t)\) decreases strictly to \(1-2/m\).
	In Qiu's interactive visualization~\cite{Qiu4}, one can vary the
	initial polygon and track both the motion of its vertices and the global dimension.
\end{remark}

\paragraph{\textbf{Techniques}}

The proof of the theorem consists of several ingredients:
\begin{itemize}
\item The balancing equation is \emph{dissipative} in the sense of Lumer--Phillips: the edge-wise dynamics is of the form \(\dot{\mathbf z}(t)=(U_t-I)\mathbf z(t)\) as in \eqref{eq:edges}, where \(U_t\) is unitary, and hence the total squared edge length of every induced polygon decreases monotonically along the flow. This dissipative structure is the driving force behind the contraction to the Gepner point.
\item Using the polygon model, we identify \(\pi\vartheta = \pi(1-\gldim)\) with the smallest exterior angle of the induced Coxeter polygons. A maximum principle for the evolution of these angles, combined with a cyclic positivity argument, yields the strict monotonicity of \(\gldim\) away from the Gepner orbit.
\item The Coxeter decomposition of the central-charge space plays a crucial role in the spectral analysis. The first Fourier component---the Gepner direction---is nonzero on the entire total-stability locus, and all other components decay exponentially relative to it. After normalization, this gives exponential convergence to the Gepner point.
\end{itemize}

\paragraph{\textbf{Contents}}

The paper is organized as follows. \Cref{sec:prelim} recalls total stability, the Dynkin polygon models, the angle formula, and the Gepner point. \Cref{sec:norm} introduces the Coxeter decomposition of the central-charge space and the normalized section. \Cref{sec:local} defines the balancing equation and proves well-posedness, strict monotonicity, and forward completeness. \Cref{sec:main} proves exponential convergence and constructs the strong deformation retraction.

\subsection*{Acknowledgments}
YF is partially supported by the National Natural Science Foundation of China (NSFC) under Grant
No.~12401053. ZH and XZ are supported by NSFC under Grant No.~12571039, and
YQ by NSFC under Grant No.~12425104.

\paragraph{\textbf{Use of generative AI}}
After developing an outline of the proof of the main theorem, we used 
ChatGPT 5.6 to help simplify the proof of strict monotonicity in \cref{prop:strict},
work out analytic details, and identify the reference to Lumer and
Phillips~\cite{LP}. ChatGPT 5.6 also suggested a proof of the exponential
convergence estimate in \cref{prop:expconv}. 
We take full responsibility for the mathematical arguments and references
in this paper.

\section{Preliminaries}\label{sec:prelim}
\subsection{Stability conditions}
Let \(\mathcal{D}\) be a triangulated category with Grothendieck group \(K(\mathcal{D})\) of finite
rank. We write \(\Ind(\mathcal{D})\) for the set of isomorphism classes of indecomposable
objects.

\begin{definition}[\cite{Bri}]
	A stability condition on \(\mathcal{D}\) is a pair \(\sigma=(Z,\mathcal{P})\), where
	\(Z:K(\mathcal{D})\to\C\) is a group homomorphism and
	\(\mathcal{P}(\phi)\subset \mathcal{D}\), \(\phi\in\R\), is a family of full additive subcategories
	satisfying:
	\begin{enumerate}
		\item if \(0\ne E\in\mathcal{P}(\phi)\), then
		\(Z(E)=m(E)e^{i\pi\phi}\) for some \(m(E)>0\);
		\item \(\mathcal{P}(\phi+1)=\mathcal{P}(\phi)[1]\);
		\item if \(\phi_1>\phi_2\), \(A_i\in\mathcal{P}(\phi_i)\), then
		\(\operatorname{Hom}(A_1,A_2)=0\);
		\item every nonzero object \(E\in\mathcal{D}\) admits a Harder--Narasimhan filtration whose
		factors lie in strictly decreasing phases;
		\item the support property holds.
	\end{enumerate}
	The nonzero objects of \(\mathcal{P}(\phi)\) are called semistable of phase \(\phi\), and
	the simple objects of \(\mathcal{P}(\phi)\) are called stable.
\end{definition}

The key result of \cite{Bri} says that all stability conditions on $\D$ form a complex manifold, denoted by \(\Stab(\mathcal{D})\), with local coordinate
\begin{equation}\label{eq:Zlocal}
\begin{aligned}
\mathcal Z:\Stab(\mathcal{D}) &\longrightarrow \operatorname{Hom}(K(\mathcal{D}),\C),\\
(Z,\mathcal{P}) &\longmapsto Z.
\end{aligned}
\end{equation}

There are two natural actions on the stability manifold \(\Stab(\mathcal{D})\).
For \(s\in\C\), the $\C$-action acts as
\begin{equation}\label{eq:Cact}
	s\cdot(Z,\mathcal{P})=\bigl(e^{-i\pi s}Z,\mathcal{P}_s\bigr),
\end{equation}
where $\mathcal{P}_s(\phi)=\mathcal{P}(\phi+\operatorname{Re}s)$.
For an autoequivalence \(\Phi\in\Aut(\mathcal{D})\), one has
\[
    \Phi(Z,\mathcal{P})=\bigl(Z\circ\Phi^{-1},\Phi(\mathcal{P})\bigr).
\]
The subgroup \(2\Z\subset\C\) acts trivially on central charges and corresponds to
the shift \([2]\).

\subsection{Global dimension and total stability}
\begin{definition}\cite{IQ,Qiu2}
	For \(\sigma=(Z,\mathcal{P})\in\Stab(\mathcal{D})\), the global dimension is
	\begin{equation}\label{eq:gldimdef}
		\gldim(\sigma)
		=
		\sup\{\phi_2-\phi_1:
		\operatorname{Hom}(\mathcal{P}(\phi_1),\mathcal{P}(\phi_2))\ne 0\}
		\in\R_{\ge 0}\cup\{+\infty\}.
	\end{equation}
\end{definition}

The function \(\gldim\) is continuous on \(\Stab(\mathcal{D})\) and invariant under both the
\(\C\)-action and autoequivalences \cite{Qiu2}.
It is a \(\mathbb{R}\)-generalization of the usual homological global dimension for algebras and abelian categories.

\begin{definition}
	A stability condition \(\sigma\) is \emph{totally stable} if every indecomposable
	object of \(\mathcal{D}\) is stable with respect to \(\sigma\). It is \emph{totally semistable}
	if every indecomposable object is semistable. We denote by \(\ToSt(\mathcal{D})\) the subspace of \(\Stab(\D)\)
	consisting of total stability conditions.
\end{definition}

A stability condition is \emph{\(\gldim\)-reachable} if the supremum in \cref{eq:gldimdef} is attained.
By \cite[Proposition~3.5]{Qiu2}, every stability condition with \(\gldim(\sigma)<1\) is totally stable, and for a \(\gldim\)-reachable stability condition one has
\begin{equation}\label{eq:totalgldim}
	\sigma\in\ToSt(\mathcal{D})
	\quad\Longleftrightarrow\quad
	\gldim(\sigma)<1.
\end{equation}
For derived categories of representations of connected acyclic quivers, the existence of total stability conditions characterizes Dynkin type, as recalled next.

\subsection{Dynkin categories}
Throughout the paper,
fix an algebraically closed field \(\mathbf k\) and
let \(Q\) denote a connected Dynkin quiver with Coxeter number \(h=h_Q\).
For the simply-laced (ADE) case, set
\[
  \mathcal D_Q=D^b(\operatorname{mod}\mathbf kQ)
\]
with Auslander--Reiten translation \(\tau\) satisfying
\begin{equation}\label{eq:tauper}
  \tau^h=[-2].
\end{equation}

For the non-simply-laced (BCFG) case, we write \(Q=R^\iota\), where \(R\) is a
simply-laced Dynkin quiver and \(\iota\) is a graph automorphism.
The four foldings used below are
\[
  B_n=D_{n+1}^{\iota},\qquad
  C_n=A_{2n-1}^{\iota},\qquad
  F_4=E_6^{\iota},\qquad
  G_2=D_4^{\iota},
\]
where \(\iota\) has order two in the first three cases and order three in
type \(G_2\); see \cite[Section~2.3]{QZ} and
\cite[Section~4, Table~2]{GL}.
Following \cite{CQ,QZ}, denote by
\(\mathcal D_Q\) the \(\iota\)-stable category of $\D_R$
and \(\ToSt(Q)\) the \(\iota\)-stable locus of \(\ToSt(R)\).
With this convention,
we will treat all Dynkin cases uniformly in this paper.

A stability-version of Gabriel's theorem is the following.

\begin{theorem}
(\cite[Theorem~3.2]{Qiu3}, cf. \cite[Theorem~5.12]{KOT})
\label{thm:exist}
The space \(\ToSt(Q)\) is nonempty if and only if \(Q\) is of Dynkin type.
\end{theorem}

\begin{remark}\label{rem:A1}
For \(Q=A_1\), we have \(h=2\), \(\tau=[-1]\), \(\gldim=0\) and \(\ToSt(Q)/\C\)
consists of a single Gepner orbit. All assertions of \cref{thm:main}
hold trivially. Throughout the proofs below we therefore assume
\(h\geq 3\), although the statements remain valid for all Dynkin types.
\end{remark}

\subsection{Stable Coxeter polygons}\label{sec:polygons}
We recall the geometric models for $\ToSt(Q)$ from \cite{QZ}.
An \(h\)-gon \(\mathbf V\) in \(\C\) consists of vertices indexed modulo $h$
\begin{equation}\label{eq:Verts}
    V_0,V_1,\ldots,V_h=V_0
\end{equation}
and nonzero oriented edges
\begin{equation}\label{eq:Edges}
z_j=V_j-V_{j-1},\qquad j\in\Z/h\Z.
\end{equation}
An $h$-gon is said to be \textit{positively convex} if all other vertices lie strictly on the left-hand side of
each oriented edge.
If \(h\) is even, it is \textit{symmetric} if \(z_{j+h/2}=-z_j\).

For a Dynkin quiver, the corresponding \(h_Q\)-gons are defined as follows (\cite[Definition~1.1]{QZ}, with indices taken modulo \(h_Q\)):
\begin{itemize}
	\item \(A_n\): an \((n+1)\)-gon, with no extra linear relation beyond closure.
	\item \(B_n\): a symmetric \(2n\)-gon with one puncture at its geometric centre.
	\item \(C_n\): a symmetric \(2n\)-gon.
	\item \(D_n\): a symmetric doubly punctured \(2(n-1)\)-gon.
	\item \(E_6\): a \(12\)-gon satisfying
	\[
	z_j+z_{j+4}+z_{j+8}=0,\qquad
	z_j-z_{j-3}+z_{j-6}-z_{j-9}=0.
	\]
	\item \(E_7\): a symmetric \(18\)-gon satisfying
	\[
	z_j+z_{j+1}+z_{j+6}+z_{j+7}+z_{j+12}+z_{j+13}=0.
	\]
	\item \(E_8\): a symmetric \(30\)-gon satisfying
	\[
	z_j+z_{j+10}+z_{j+20}=0,\qquad
	z_j+z_{j+6}+z_{j+12}+z_{j+18}+z_{j+24}=0.
	\]
	\item \(F_4\): a symmetric \(12\)-gon satisfying the \(E_6\) relations above.
	\item \(G_2\): a symmetric \(6\)-gon satisfying
	\[
	z_j+z_{j+2}+z_{j+4}=0.
	\]
\end{itemize}

In type \(D_n\), stability further requires the two punctures to lie inside the
level-\((n-2)\) diagonal-gon. In types \(E_n,\ n = 6, 7, 8\), the ice and fire cores must
lie inside the level-\((n-3)\) diagonal-gon. In type \(F_4\) the condition is the
folded \(E_6\) core condition, and in types \(B,C,G\) it is the folded condition
obtained from the corresponding simply-laced model. 

For a positively convex polygon
the level-\(k\) diagonal-gon is the convex region bounded by the oriented
length-\(k\) diagonals \(V_jV_{j+k}\), on their left-hand sides
\cite[Definitions~1.1 and~1.2]{QZ}.
These strict inequalities are open in the full polygon data. In type \(D_n\)
the data include the position of one puncture relative to the centre of the
outer polygon. Central symmetry determines the other puncture.

For \(\sigma=(Z,\mathcal{P})\in\ToSt(Q)\) and \(M\in\Ind(\mathcal{D}_Q)\), the induced (positively convex) $h$-gon is given by
\begin{equation}\label{eq:VM}
    \mathbf{V}^M=(0=V_0^M,V_1^M,\ldots,V_h^M=V_0^M)
\end{equation}
whose edges record the central charges along the \(\tau\)-orbit of \(M\):
\begin{equation}\label{eq:orbitedges}
	z_j^M=V_j^M-V_{j-1}^M=Z(\tau^{-j}M),
	\qquad j\in\Z/h\Z .
\end{equation}
The orbit sum vanishes in the Grothendieck group by \cite[Proposition~3.2]{QZ},
and \cite[Proposition~3.6]{QZ} gives positive convexity.
We denote by \(\Stgon(Q)\) the space of stable \(h_Q\)-gons in \(\C\)
up to translation.

\begin{theorem}[{\cite{QZ}}]
\label{thm:QZbiholo}
Let \(Q\) be a Dynkin quiver. Then there is a biholomorphism
\begin{equation}\label{eq:QZbiholo}
  Z_{h_Q}:\ToSt(Q)/[2]\xrightarrow{\ \sim\ }\Stgon(Q).
\end{equation}
Moreover, this biholomorphism is equivariant with respect to the scalar
action \(\C^*\cong \C/2\Z\).  Hence it descends to a biholomorphism
\[
  \ToSt(Q)/\C \xrightarrow{\ \sim\ } \mathrm{Sth}(Q),
\]
where $\mathrm{Sth}(Q)$ denotes the space of stable \(h_Q\)-gons up to orientation-preserving similarity.
\end{theorem}

\subsection{The angle formula and the Gepner point}
For a positively convex $h$-gon $\mathbf{V}$ as in \cref{eq:Verts},
let \(\pi\Theta_j\) be the interior angle at vertex \(V_j\),
with exterior angle \(\pi(1-\Theta_j)>0\) from \(z_j\) to \(z_{j+1}\).

\begin{theorem}[{\cite[Theorem~3.7]{QZ}, \cite[Theorem~4.7]{Qiu2}, \cite[Theorem~3.1]{Qiu3}}]
\label{thm:angle}
Let \(Q\) be of Dynkin type with \(h\ge3\) and let \(\sigma\in\ToSt(Q)\).
\begin{enumerate}
  \item The global dimension of $\sigma$ is given by
  \begin{equation}\label{eq:angleformula}
    \gldim(\sigma)=\max_{M,j}\Theta_j^M .
  \end{equation}

  \item There is a unique \(\C\)-orbit of Gepner stability conditions \(\sigma_G\in\ToSt(Q)\), characterized by
  \begin{equation}\label{eq:Gepner}
    \tau(\sigma_G)=\left(-\frac{2}{h}\right)\cdot\sigma_G .
  \end{equation}
 In simply-laced type the Gepner condition is constructed in \cite{KST}; see \cite[Theorem~3.1]{Qiu3} for the folded types. The locus where the global dimension attains its minimum is \(\C\cdot\sigma_G\), and
  \begin{equation}\label{eq:Gepmin}
    \min_{\sigma\in\ToSt(Q)}\gldim(\sigma)=\gldim(\sigma_G)=1-\frac{2}{h}.
  \end{equation}
\end{enumerate}
\end{theorem}

Set
  \begin{equation}\label{eq:thetadef}
    \vartheta(\sigma):=1-\gldim(\sigma)
    =\min_{M,j}(1-\Theta_j^M),
  \end{equation}
which measures the smallest `slack' in the convex polygon.
Then
  \begin{equation}\label{eq:thetabounds}
    0<\vartheta(\sigma)\le \frac{2}{h}
  \end{equation}
and the central-charge part of \cref{eq:Gepner} is
\[
    Z_G\circ\tau^{-1}=\zeta_hZ_G
\]
for $\zeta_h=e^{2\pi\ii/h}$ and $\sigma_G=(Z_G,\mathcal{P}_G)$.

\section{Normalized sections of projective total stability spaces}
\label{sec:norm}
In this section, we use the Coxeter decomposition of the
central-charge space to obtain a normalization of $\ToSt(Q)/\C$.
\subsection{Coxeter decomposition}
Consider the central-charge space
\[
\mathbf K^Q_\C:=
\begin{cases}
	\Hom(K(\mathcal D_Q),\C), & Q\text{ of simply-laced type},\\
	\Hom(K(\mathcal D_R),\C)^\iota, & Q=R^\iota
\end{cases}
\]
with the induced \(\tau^*\) action given by \(\tau^*Z=Z\circ\tau\).
Since the double shift acts trivially on the
Grothendieck group, \cref{eq:tauper} gives\((\tau^*)^h=I\). Hence \(\tau^*\) is diagonalizable, with eigenspace decomposition
\begin{equation}\label{eq:Coxdec}
	\mathbf K^Q_\C
	=\bigoplus_{m\in\mathbb Z/h\mathbb Z}E_m,
	\qquad E_m:=\ker(\tau^*-\zeta_h^{-m}I).
\end{equation}
The nonzero summands are indexed by the Coxeter exponents, and exponent \(1\)
has multiplicity one \cite[\S\S~3.19--3.20]{Hum}. The central-charge identity
following \cref{eq:thetabounds} therefore gives
\begin{equation}\label{eq:GepE}
	E_1=\C Z_G
\end{equation}
for any representative \(Z_G\) of the Gepner central charge.

Let \(\Pi_m\) denote the projection onto \(E_m\) for \(m\in\Z/h\Z\).
These projections satisfy
\[\begin{cases}
  \Pi_m\Pi_n=\delta_{mn}\Pi_m,
  \\
  \sum_m\Pi_m=I,
  \\
  \tau^*\Pi_m=\zeta_h^{-m}\Pi_m.
\end{cases}\]
By the standard Fourier inversion formula for $\Z/h\Z$, we have
\begin{equation}\label{eq:Pi}
  \Pi_m
  :=\frac1h\sum_{r=0}^{h-1}\zeta_h^{mr}(\tau^*)^r.
\end{equation}

Denote by $Z_m:=\Pi_mZ$ for $Z\in\mathbf K^Q_\C$.
The following two results show that the projection \(\Pi_1Z\) is nonzero for every \(\sigma\in\ToSt(Q)\).
This is essentially a consequence of an elementary geometric fact
about convex polygons.

\begin{lemma}\label{lem:Fourier}
Let $\mathbf V$ be a positively oriented convex \(h\)-gon (so that $h\ge3$)
with vertices \cref{eq:Verts} and edges \cref{eq:Edges}.
Consider the Fourier transformations
\begin{gather*}
  \widehat V_m:=\frac1h\sum_{j=0}^{h-1}V_j\zeta_h^{-mj}
    \quad \text{and} \quad
  \widehat z_m:=\frac1h\sum_{j=0}^{h-1}z_j\zeta_h^{-mj}
\end{gather*}
satisfying
\begin{equation}\label{eq:Fshift}
  \widehat z_m=(1-\zeta_h^{-m})\widehat V_m.
\end{equation}
Then \(\widehat z_1\neq0\).
\end{lemma}

\begin{proof}
Let \(\Lambda\) be the \(2\pi\)-periodic function defined on
\([ -\pi,\pi]\) by
\[
  \Lambda(t)=
  \begin{cases}
    1-\dfrac{h|t|}{2\pi},& |t|\leq\dfrac{2\pi}{h},\\[6pt]
    0,& \dfrac{2\pi}{h}<|t|\leq\pi.
  \end{cases}
\]
The map
\[
  \gamma:S^1\to\C,\qquad
  \gamma(e^{\ii t}):=\sum_{j=0}^{h-1}V_j
  \Lambda\!\left(t-\frac{2\pi j}{h}\right)
\]
is the piecewise-linear orientation-preserving homeomorphism from \(S^1\)
onto the boundary of \(\mathbf V\) which sends \(\zeta_h^j\) to \(V_j\).
If
\[
  c_m:=\frac1{2\pi}\int_0^{2\pi}\gamma(e^{\ii t})\e^{-\ii mt}\dd t,
\]
then a direct computation gives
\begin{equation}\label{eq:chat}
  c_m=
  \left(\frac{\sin(m\pi/h)}{m\pi/h}\right)^2\widehat V_m.
\end{equation}

Let \(H:\mathbb D\to\C\) be the Poisson extension of \(\gamma\). The
Rad\'o--Kneser--Choquet theorem
\cite[Section~3.1]{Dur} shows that \(H\) is a one-to-one,
orientation-preserving harmonic map onto the convex domain bounded by
\(\mathbf V\). By Lewy's theorem \cite[Theorem~1]{Lew},
\[
  J_H(0)=|c_1|^2-|c_{-1}|^2>0.
\]
Thus \(c_1\neq0\). Formula \cref{eq:chat} gives
\(\widehat V_1\neq0\), and the conclusion follows from
\cref{eq:Fshift}.
\end{proof}

As a corollary, we have the following.

\begin{proposition}\label{prop:Gepmode}
For any \(\sigma=(Z,\mathcal P)\in\ToSt(Q)\) and any indecomposable \(M\), one has
\begin{equation}\label{eq:firstproj}
  (\Pi_1Z)(M)
  =\frac1h\sum_{j=0}^{h-1}Z(\tau^{-j}M)\zeta_h^{-j}\neq0.
\end{equation}
In particular, \(\Pi_1Z\neq0\).
\end{proposition}

\begin{proof}
If \(Q=A_1\), the central-charge space is one-dimensional and the assertion
is immediate. Assume that \(h\geq3\). Evaluating
\cref{eq:Pi} at \(M\), using \(\tau^h=[-2]\), and replacing
\(r\) by \(-j\) modulo \(h\), we obtain \cref{eq:firstproj}. Its
right-hand side is the first Fourier coefficient of the edge sequence of the
induced Coxeter polygon of \(M\), which is nonzero by
\cref{lem:Fourier}.
\end{proof}

\subsection{The normalized section}

Fix an indecomposable object \(R_0\) and the representative
\(\sigma_G=(Z_G,\mathcal P_G)\) of the Gepner orbit for which
\(\phi_{\sigma_G}(R_0)=0\) and \(Z_G(R_0)=1\).
By \cref{eq:GepE}, there is a unique linear functional
\(\ell:\mathbf K^Q_\C\to\C\) such that
\begin{equation}\label{eq:ell}
	\Pi_1Z=\ell(Z)Z_G.
\end{equation}
In particular \(\ell(Z)=(\Pi_1 Z)(R_0)\), which is nonzero on
\(\ToSt(Q)\) by \cref{prop:Gepmode}. The spectral estimates below use
the normalized central charge \(Z/\ell(Z)\).

For the quotient of stability conditions themselves, use the real phase
\(\phi_\sigma(R_0)\) of the stable object \(R_0\). Define
\[
S_G^0:=\{\sigma\in\ToSt(Q):Z_\sigma(R_0)=1,\quad
\phi_\sigma(R_0)=0\}.
\]

\begin{proposition}\label{prop:slice}
The quotient map restricts to a biholomorphism
\[
  q_0:S_G^0\xrightarrow{\ \sim\ }\ToSt(Q)/\C.
\]
The action map \(S_G^0\times\C\to\ToSt(Q)\),
\((\eta,w)\mapsto w\cdot\eta\), is a biholomorphism.
\end{proposition}

\begin{proof}
For $\sigma=(Z,\mathcal{P})$, let
\[ s(\sigma):=\phi_\sigma(R_0)-\frac{\ii}{\pi}\log |Z(R_0)|
    \quad\text{and}\quad 
    N(\sigma):=s(\sigma)\cdot\sigma .
\]
The phase of \(R_0\) varies continuously on \(\ToSt(Q)\), and hence
\(s\) is locally the holomorphic branch
\((\ii\pi)^{-1}\log Z(R_0)\) determined by that phase.
Formula \cref{eq:Cact} gives \(s(w\cdot\sigma)=s(\sigma)-w\). Thus
\(S_G^0=s^{-1}(0)\), and the derivative of \(s\) in the orbit
direction is \(-1\). The holomorphic implicit function theorem makes
\(S_G^0\) a complex submanifold of codimension one.
Each orbit meets it in the point \(N(\sigma)\).
The holomorphic map \(\sigma\mapsto (N(\sigma),-s(\sigma))\) is inverse
to the action map. In these coordinates, the quotient map is projection
onto \(S_G^0\), which proves the assertion about \(q_0\).
\end{proof}

\section{The balancing equation and flow}\label{sec:local}
In this section we introduce a dissipative equation and
show that it induces a nice semiflow on $\ToSt(Q)$.

\subsection{The balancing equation}

\begin{definition}\label{def:balance}
For \(\sigma=(Z,\mathcal P)\in\ToSt(Q)\), consider the vector field whose
central-charge component is
\begin{equation}\label{eq:vecfield}
  F(\sigma)=
    \e^{\ii\pi \vartheta(\sigma)} Z\circ\tau-Z,
\end{equation}
where \(\vartheta(\sigma):=1-\gldim(\sigma)\). The associated \emph{balancing equation}
is the ordinary differential equation
\begin{equation}\label{eq:balance}
  \dot Z_t=\e^{\ii\pi\vartheta_t}Z_t\circ\tau-Z_t, \qquad t\in\mathbb{R}
\end{equation}
where \(\vartheta_t:=\vartheta(\sigma_t)\).
\end{definition}

For any induced $h$-gon \(\mathbf V^M\) in \cref{eq:VM}, write \(z_j^M(t):=Z_t(\tau^{-j}M)\). Then \cref{eq:balance}
yields the edge-wise ODE
\begin{equation}\label{eq:edgeode}
  \dot z_j^M(t)=\e^{\ii\pi\vartheta_t}z_{j-1}^M(t)-z_j^M(t).
\end{equation}
Since the right-hand side of \cref{eq:edgeode} is linear in the edge
vectors and \(\tau\) preserves all linear relations in \(K(\mathcal D_Q)\),
the flow automatically preserves the relations defining the stable $h$-gons in \cref{sec:polygons}.
Thus the ODE is well-defined on the space of stable Coxeter polygons.

We omit the superscript \(M\) when no confusion is possible and write
\[
  z_j(t)=r_j(t)\e^{\ii\pi\phi_j(t)},\qquad r_j(t)>0,
  \qquad \phi_j(t)-\phi_{j-1}(t)=1-\Theta_{j-1}(t).
\]
Substituting this polar form into \cref{eq:edgeode} and separating real
and imaginary parts yields the system
\begin{equation}\label{eq:phaseode}
  \pi\dot\phi_j(t)
  =-\frac{r_{j-1}(t)}{r_j(t)}
  \sin\!\bigl(\pi((1-\Theta_{j-1}(t))-\vartheta_t)\bigr),
\end{equation}
\begin{equation}\label{eq:angleode}
\begin{split}
  \frac{\dd}{\dd t}(1-\Theta_j(t))
  ={}&\frac{r_{j-1}(t)}{\pi r_j(t)}
  \sin\!\bigl(\pi((1-\Theta_{j-1}(t))-\vartheta_t)\bigr)\\
  &-\frac{r_j(t)}{\pi r_{j+1}(t)}
  \sin\!\bigl(\pi((1-\Theta_j(t))-\vartheta_t)\bigr),
\end{split}
\end{equation}
and
\begin{equation}\label{eq:lenode}
  \dot r_j(t)=r_{j-1}(t)
  \cos\!\bigl(\pi((1-\Theta_{j-1}(t))-\vartheta_t)\bigr)-r_j(t).
\end{equation}

We shall use \(D^+\) to denote the \emph{upper Dini derivative}:
\begin{gather}\label{eq:Dini}
    D^+f(t):=\limsup_{\epsilon\downarrow0}\frac{f(t+\epsilon)-f(t)}{\epsilon}.
\end{gather}
For a time-indexed real-valued family \(f_t\), the notation \(D^+f_t\) means the upper Dini derivative of the function \(t\mapsto f_t\) at time \(t\).
We write \(\Psi\) for the edge shift operator on \(h\)-tuples, defined by \((\Psi \mathbf z)_j:=z_{j-1}\).

\begin{proposition}\label{prop:localflow}
The vector field \cref{eq:vecfield} is locally Lipschitz on
\(\ToSt(Q)\). Hence, for every \(\sigma_0\in\ToSt(Q)\), the balancing
equation admits a unique maximal forward solution
\[
\begin{array}{rl}
	\sigma\colon [0,T_{\max}) & \longrightarrow \ToSt(Q)\\
	t & \longmapsto \sigma_t.
\end{array}
\]
For every \(0\leq t<T_{\max}\), solutions starting sufficiently close to
\(\sigma_0\) exist on \([0,t]\) and depend continuously on the initial value.
Moreover, \(\vartheta_t\) is nondecreasing and satisfies
\[
  0<\vartheta_0\leq\vartheta_t\leq\frac2h,
  \qquad 0\leq t<T_{\max}.
\]
\end{proposition}

\begin{proof}
By \cref{eq:QZbiholo}, we may work in local edge coordinates on the open
space of stable Coxeter polygons. Since every edge is nonzero, its argument
admits a continuous local branch; each angle \(\Theta_j^M\) is therefore
real analytic in these coordinates. Formulas \cref{eq:angleformula} and
\cref{eq:thetadef}, together with the finiteness of the set of pairs
\((M,j)\) modulo \([2]\), imply that \(\gldim\) and \(\vartheta\) are locally
Lipschitz. The map \(Z\mapsto Z\circ\tau\) is linear, and for \(\sigma,\sigma'\in\ToSt(Q)\),
\[
|\e^{\ii\pi\vartheta(\sigma)}-\e^{\ii\pi\vartheta(\sigma')}|\leq\pi|\vartheta(\sigma)-\vartheta(\sigma')|,
\]
so the vector field \(F\) is locally Lipschitz. The usual
Picard--Lindel\"of theorem then gives local existence, uniqueness, maximal
extension, and continuous dependence.

We now prove the monotonicity of \(\vartheta\). For a fixed time \(t\), let
\[
  I(t):=\{(M,j):1-\Theta_j^M(t)=\vartheta_t\}.
\]
For \((M,j)\in I(t)\), \cref{eq:angleode} becomes
\[
  \frac{\dd}{\dd t}(1-\Theta_j^M(t))
  =\frac{r_{j-1}^M(t)}{\pi r_j^M(t)}
  \sin\!\bigl(\pi((1-\Theta_{j-1}^M(t))-\vartheta_t)\bigr)\geq0,
\]
because \(0\leq(1-\Theta_{j-1}^M(t))-\vartheta_t<1\). Since \(\vartheta_t\) is
the minimum of finitely many \(C^1\) functions, the finite-dimensional
Danskin formula yields
\[
  D^+\vartheta_t
  =\min_{(M,j)\in I(t)}
  \frac{\dd}{\dd t}(1-\Theta_j^M(t))\geq0.
\]
Since \(\vartheta_t\) is locally Lipschitz, the displayed inequality implies that its derivative is nonnegative almost everywhere, hence \(\vartheta_t\) is nondecreasing. The remaining bounds follow from
\cref{eq:thetabounds}. For the locally Lipschitz form of the Danskin
formula, we refer to \cite{Dan,Cla}.
\end{proof}

\subsection{Dissipation and strict monotonicity}

Write
\begin{equation*}
\mathbf z(t):=(z_0(t),\ldots,z_{h-1}(t))^{\mathrm t}.
\end{equation*}
 
The edge equation can be written as
\begin{equation}\label{eq:edges}
	\dot{\mathbf z}(t)=(U_t-I)\mathbf z(t),
\end{equation}

where \(U_t\) is the cyclic edge shift multiplied by \(\e^{\ii\pi\vartheta_t}\), and is therefore unitary.
For each fixed \(t\), the operator \(U_t - I\) is dissipative in the sense of \cite{LP}; the following finite-dimensional identity follows directly from the edge equation.

Recall that the \emph{upper Dini derivative} is defined as in \cref{eq:Dini}.

\begin{proposition}\label{prop:diss}
For every induced Coxeter polygon along the flow, the maximum edge length is nonincreasing in the
upper Dini sense (i.e. its upper Dini derivative is nonpositive), and
\begin{equation}\label{eq:diss}
  \frac{\dd}{\dd t}\sum_{j=0}^{h-1}|z_j^M(t)|^2
  =-\sum_{j=0}^{h-1}
  \bigl|z_j^M(t)-\e^{\ii\pi\vartheta_t}z_{j-1}^M(t)\bigr|^2\leq0.
\end{equation}
Equality holds if and only if the polygon is regular and
\(\vartheta_t=2/h\).
\end{proposition}

\begin{proof}
Suppose that \(r_j(t)\) is maximal among the edge lengths. By
\cref{eq:lenode},
\[
  \dot r_j(t)\leq r_{j-1}(t)-r_j(t)\leq0.
\]
The upper Dini derivative of the maximum is therefore nonpositive. Taking the
real scalar product of \cref{eq:edgeode} with \(z_j^M(t)\) and summing over
\(j\) gives \cref{eq:diss}. Equality holds precisely when
\begin{gather}\label{eq:eq}
  z_j^M(t)=\e^{\ii\pi\vartheta_t}z_{j-1}^M(t),\qquad
  \forall j.
\end{gather}
It follows that \(\e^{\ii\pi h\vartheta_t}=1\). Together with
\cref{eq:thetabounds}, this yields \(\vartheta_t=2/h\). The edges then
have equal lengths and successive exterior turns \(2\pi/h\).
\end{proof}

\begin{remark}
The right-hand side of \cref{eq:diss} measures the deviation from
	the edge relations \eqref{eq:eq} and vanishes precisely on the Gepner orbit.
	We include \cref{prop:diss} to illustrate the dissipative nature of the
	balancing flow. The proofs of strict monotonicity and convergence do
	not rely on this proposition.
\end{remark}

We now prove the strict monotonicity of the global dimension outside the Gepner orbit. The key point is that any interval on which
\(\vartheta_t\) is constant must lie entirely in the Gepner orbit.

\begin{proposition}\label{prop:strict}
Let \(\sigma_t\) be a solution of \cref{eq:balance}. If \(t_2>t_1\) and
\(\sigma_{t_1}\) is not on the Gepner orbit, then
\[
  \gldim(\sigma_{t_2})<\gldim(\sigma_{t_1}).
\]
Consequently, the Gepner orbit is the unique local-minimum locus of \(\gldim\)
on \(\ToSt(Q)\).
\end{proposition}

\begin{proof}
We first record a technical observation: if \(\vartheta_t\) is constant on an
interval \(I\), then the trajectory on \(I\) lies on the Gepner orbit.

Indeed, suppose \(\vartheta_t=a\) on \(I\). For each induced polygon, let
\[
  u_j(t):=(1-\Theta_j(t))-a\geq 0 .
\]
Then \cref{eq:angleode} becomes
\[
  \dot u_j(t)=
  \frac{r_{j-1}(t)}{r_j(t)}c(u_{j-1}(t))u_{j-1}(t)
  -
  \frac{r_j(t)}{r_{j+1}(t)}c(u_j(t))u_j(t),
\]
where
\[
  c(u):=
  \begin{cases}
    \dfrac{\sin(\pi u)}{\pi u},&u>0,\\[6pt]
    1,&u=0.
  \end{cases}
\]
All coefficients are positive, since \(0\leq u_j(t)<1\).

We shall use the following elementary positivity observation. Suppose
\(v_j(t)\geq0\), with indices taken modulo \(h\), satisfies
\[
  \dot v_j(t)=b_j(t)v_{j-1}(t)-d_j(t)v_j(t),
\]
where \(b_j,d_j\) are continuous and positive. If \(v(t_0)\neq0\), then
\(v_j(t)>0\) for every \(j\) and every \(t>t_0\). Indeed, the explicit
formula
\[
  v_j(t)=
  \e^{-\int_{t_0}^t d_j(s)\dd s}
  \left(
    v_j(t_0)+
    \int_{t_0}^t
    \e^{\int_{t_0}^s d_j(q)\dd q}b_j(s)v_{j-1}(s)\dd s
  \right)
\]
shows that a positive component remains positive and makes its successor
positive at every later time. Iterating around the cycle proves the claim.

Assume now that \(a<2/h\). For every induced polygon,
\[
  \sum_{j=0}^{h-1}u_j(t)=2-ha>0.
\]
Choose \(t_0\) in the interior of \(I\). Applying the positivity observation
to each induced polygon shows that every component of every induced polygon
is positive for all \(t>t_0\) sufficiently close to \(t_0\) and still in
\(I\). Since there are only finitely many induced polygons modulo \([2]\),
their common minimum is then positive. This contradicts
\[
  \min_{M,j}\bigl((1-\Theta_j^M(t))-a\bigr)=0,
\]
which follows from the definition of \(\vartheta\). Hence \(a=2/h\).

Therefore every exterior angle is at least \(2\pi/h\), and since the total
exterior turn is \(2\pi\), all exterior angles are equal to \(2\pi/h\). By
\cref{eq:angleformula},
\[
  \gldim(\sigma_t)=1-\frac{2}{h},\qquad t\in I.
\]
By \cref{thm:angle}\,(2), this minimum is attained precisely on the Gepner
orbit. Hence the trajectory on \(I\) lies on the Gepner orbit, proving the
observation.

Now suppose \(t_2>t_1\) and \(\sigma_{t_1}\) is not on the Gepner orbit.
Since \(\vartheta_t\) is nondecreasing, if \(\vartheta_{t_2}=\vartheta_{t_1}\),
then \(\vartheta\) is constant on \([t_1,t_2]\), so the observation would
force \(\sigma_{t_1}\) to lie on the Gepner orbit, a contradiction. Thus
\(\vartheta_{t_2}>\vartheta_{t_1}\), equivalently,
\[
  \gldim(\sigma_{t_2})<\gldim(\sigma_{t_1}).
\]
Finally, this strict decrease rules out non-Gepner local minima of
\(\gldim\) along any trajectory. Since the Gepner orbit is already the
global minimum (by \cref{eq:Gepmin}), it is the unique
local-minimum locus.
\end{proof}

Finally, \(\gldim\) is \(\C\)-invariant and the vector field
\cref{eq:vecfield} is homogeneous in the central charge. Hence the local
flow is \(\C\)-equivariant. In the folded case, \(\iota\) preserves \(\gldim\) and commutes with \(\tau\), so the ambient vector field is \(\iota\)-equivariant. Uniqueness then keeps the solution from an \(\iota\)-fixed initial condition in the fixed locus throughout its interval of existence.

\subsection{Forward completeness}

It remains to rule out finite-time escape through the boundary of the
total-stability locus. We first show that the central charge has a finite-time
limit with no vanishing indecomposable central charges, and then use the
finite-type continuation criterion below to obtain a limit in \(\ToSt(Q)\).

\begin{lemma}\label{lem:finlimit}
Suppose that a solution of \cref{eq:balance} is defined on \([0,T)\),
where \(T<\infty\). Then its central charge has a limit
\(Z_T\in\mathbf K^Q_\C\) as \(t\to T^-\), and moreover \(Z_T(M)\neq0\) for
every indecomposable object \(M\).
\end{lemma}

\begin{proof}
We first prove the existence of the limit. For any norm on the space of
central charges,
\[
  \norm{\dot Z_t}\leq\bigl(1+\norm{\tau^*}\bigr)\norm{Z_t},
  \qquad \tau^*Z:=Z\circ\tau.
\]
Gronwall's inequality \cite[Section 2, Theorem 1]{Wal} yields
\[
  \norm{Z_t}
  \leq\norm{Z_0}\exp\!\bigl((1+\norm{\tau^*})t\bigr).
\]
Equation \cref{eq:balance} then gives a uniform bound for
\(\norm{\dot Z_t}\) on \([0,T)\). Thus \(Z_t\) is uniformly Lipschitz and
therefore has a limit as \(t\to T^-\).

It remains to prove the nonvanishing. By \cref{prop:localflow},
\(0<\vartheta_0\leq\vartheta_t\leq2/h\). Hence \(\vartheta_t\) has a
limit \(\vartheta_T\in[\vartheta_0,2/h]\). Since \(h\geq3\), we have \(0<\vartheta_T<1\), which is needed for the sine sign in the argument below.

For a fixed induced polygon, write
\[
  \mathbf z^M(t):=(z_0^M(t),\ldots,z_{h-1}^M(t))^{\mathrm t}.
\]
Then \cref{eq:edgeode} is the linear system
\[
  \dot{\mathbf z}^M(t)
  =\bigl(\e^{\ii\pi\vartheta_t}\Psi-I\bigr)\mathbf z^M(t),
\]
where \(\Psi\) is the edge shift operator defined above.

The coefficient matrix extends
continuously to \([0,T]\), so \(\mathbf z^M(t)\) extends to a \(C^1\) solution
on this closed interval. If \(\mathbf z^M(T)=0\), uniqueness for the linear
terminal value problem would imply \(\mathbf z^M(t)=0\) on \([0,T]\),
contradicting the nonvanishing of the polygon for \(t<T\). Thus
\(\mathbf z^M(T)\neq0\).

It remains to rule out componentwise vanishing. Suppose, for contradiction,
that some component vanishes. We may choose \(j\) such that
\[
  z_j^M(T)=0,\qquad z_{j-1}^M(T)\neq0.
\]
From the edge equation \cref{eq:balance}, we have the asymptotic
expansion
\[
  z_j^M(t)=-(T-t)\e^{\ii\pi\vartheta_T}z_{j-1}^M(T)+o(T-t).
\]
Consequently,
\[
  \operatorname{Im}\!\left(
    \overline{z_{j-1}^M(t)}z_j^M(t)
  \right)
  =-(T-t)|z_{j-1}^M(T)|^2\sin(\pi\vartheta_T)+o(T-t)<0
\]
for \(t<T\) sufficiently close to \(T\). This contradicts the positive
exterior turn from \(z_{j-1}^M(t)\) to \(z_j^M(t)\). Hence every component
of every induced polygon is nonzero at \(T\).
\end{proof}

\begin{lemma}\label{lem:finite-cont}
Let \(\sigma_t = (Z_t,\mathcal P_t)\), \(0\le t<T<\infty\), be a continuous family in \(\ToSt(Q)\).
Suppose that \(Z_t\to Z_T\), that \(Z_T(M)\neq0\) for every indecomposable \(M\), and that
\[
\gldim(\sigma_t)\le c<1 \qquad (0\le t<T).
\]
Then \(\sigma_t\) has a unique limit \(\sigma_T\in\ToSt(Q)\) with central charge \(Z_T\).
\end{lemma}

\begin{proof}
Choose representatives \(M_1,\ldots,M_N\) of the indecomposable objects modulo \([2]\). Write \(\phi_t(M):=\phi_{\sigma_t}(M)\) for the phase of an indecomposable object \(M\) along the family. Since \(Z_T(M_i)\neq0\), a branch of the argument exists in a neighbourhood of \(Z_T(M_i)\), so the continuous phases \(\phi_t(M_i)\) have finite limits \(\phi_T(M_i)\). Extend these limits by \(\phi_T(M[k]) = \phi_T(M) + k\).

Define \(\mathcal{P}_T(\phi)\) to be the additive subcategory generated by indecomposables with limiting phase \(\phi\). The central-charge and shift axioms follow by taking limits. If \(\phi_T(M) > \phi_T(N)\), the same strict inequality holds for all \(t\) sufficiently close to \(T\), and hence \(\operatorname{Hom}(M,N) = 0\). Thus the required Hom-vanishing axiom holds. Every object is a finite direct sum of indecomposables; grouping these summands by decreasing limiting phase gives its Harder-Narasimhan filtration.

For every pair of indecomposables with a nonzero morphism, passage to the limit gives a phase gap at most \(c\). Consequently this slicing has global dimension at most \(c<1\). Its nonzero phases form a finite set modulo \(\mathbb{Z}\). In an interval shorter than \(1-c\), extensions between its semistable factors vanish; its slices are therefore semisimple with finitely many simple objects, and the slicing is locally finite. In particular, each indecomposable is stable.

For completeness, fix a norm on \(K(\mathcal{D}_Q)\otimes\mathbb{R}\) and set
\[
C := \max_i \frac{\|[M_i]\|}{|Z_T(M_i)|} < \infty.
\]
If \(E\) is semistable, all its indecomposable summands have the same phase, so \(\|[E]\| \le C|Z_T(E)|\). This proves the support property and shows that \(\sigma_T = (Z_T,\mathcal{P}_T)\) is a total stability condition.

Finally, let
\[
\epsilon_t := \max_i\left\{|\phi_t(M_i)-\phi_T(M_i)|, \left|\log\frac{|Z_t(M_i)|}{|Z_T(M_i)|}\right|\right\} \longrightarrow 0.
\]
For any object, its extreme Harder-Narasimhan phases are the extreme phases of its indecomposable summands, and its mass is the sum of their absolute central charges. Hence its phase and logarithmic mass differences are bounded by \(\epsilon_t\). This is convergence in the stability-condition topology and also proves uniqueness. In folded types the limit remains \(\iota\)-invariant, so the same argument applies.
\end{proof}

\begin{proposition}\label{prop:endpoint}
Every trajectory solving \cref{eq:balance} on a finite interval
\([0,T)\) extends uniquely to a point \(\sigma_T\in\ToSt(Q)\) with central
charge \(Z_T\).
\end{proposition}

\begin{proof}
By \cref{lem:finlimit}, \(Z_t\) converges to \(Z_T\) with
\(Z_T(M)\neq0\) for every indecomposable \(M\). By \cref{prop:localflow},
\(\gldim(\sigma_t)\leq\gldim(\sigma_0)<1\) throughout \([0,T)\).
Applying \cref{lem:finite-cont} gives the unique limit
\(\sigma_T\in\ToSt(Q)\) with central charge \(Z_T\).
\end{proof}

We can now pass from the local solution to the global semiflow.

\begin{corollary}\label{cor:globalflow}
Every trajectory of \cref{eq:balance} starting in \(\ToSt(Q)\) exists
for all \(t\geq0\) and remains in \(\ToSt(Q)\). The solutions define a
continuous \(\C\)-equivariant semiflow
\[
\begin{array}{rl}
	\Phi:[0,\infty)\times\ToSt(Q)&\longrightarrow\ToSt(Q)\\
(t,\sigma)&\longmapsto\Phi_t(\sigma).
\end{array}
\]
\end{corollary}

\begin{proof}
Let \([0,T_{\max})\) be the maximal interval of the solution starting at
\(\sigma_0\). If \(T_{\max}<\infty\), \cref{prop:endpoint} gives
an endpoint \(\sigma_{T_{\max}}\in\ToSt(Q)\). Applying
\cref{prop:localflow} with this initial value
extends the solution beyond \(T_{\max}\), a contradiction. Hence
\(T_{\max}=\infty\). Continuity and the semiflow property follow from
uniqueness and continuous dependence, while \(\C\)-equivariance was proved
above.
\end{proof}

\section{Convergence and deformation retraction}\label{sec:main}
In this section we study the long-time behaviour of the balancing flow and
prove the topological part of \cref{thm:main}.
Along a trajectory of the balancing semiflow starting at \(x\),
write \(Z_t(x)\) for its central charge at time \(t\) and set
\begin{equation}\label{eq:first-scalar}
\begin{cases}
	l_t(x):=\ell(Z_t(x))\ne0,\\
	\widehat Z_t(x):=Z_t(x) / l_t(x)
\end{cases}
	\end{equation}
satisfying \eqref{eq:ell}, i.e. $\Pi_1Z_t(x)=l_t(x)Z_G$.
Here \(\ell\) is the linear functional in \eqref{eq:ell}.
When the initial value is fixed, we suppress it and write \(Z_t,l_t,\widehat Z_t\). We use the same notation for the induced flow on \(\ToSt(Q)/[2]\)

\subsection{Spectral convergence}\label{sec:spectral}
The first Coxeter component is precisely the Gepner direction (see \cref{eq:GepE}). We now show that the
balancing flow exponentially suppresses every other nonzero component relative to
it.
Along a trajectory, write \(Z_m(t):=\Pi_m Z_t\) for the \(m\)-th Coxeter component.

\begin{proposition}\label{prop:expconv}
Fix \(\textcolor{blue}{\underline{\vartheta}}\in(0,2/h]\). There exists \(c>0\) such that, for every
solution satisfying
\(\vartheta_t\in[\textcolor{blue}{\underline{\vartheta}},2/h]\) and every \(m\neq1\),
\[
  \frac{\norm{Z_m(t)}}{\norm{Z_1(t)}}
  \leq
  \e^{-ct}
  \frac{\norm{Z_m(0)}}{\norm{Z_1(0)}}.
\]
\end{proposition}

\begin{proof}
We first derive the evolution equation for the Fourier components.
Formula \cref{eq:Pi} gives \(\Pi_m\tau^*=\zeta_h^{-m}\Pi_m\). Applying \(\Pi_m\) to
\cref{eq:balance} yields
\[
  \dot Z_m(t)
  =\left(\e^{\ii\pi(\vartheta_t-2m/h)}-1\right)Z_m(t),
\]
whose integration gives
\[
  Z_m(t)
  =\exp\!\left(
    \int_0^t
    \left(\e^{\ii\pi(\textcolor{blue}{\vartheta_u}-2m/h)}-1\right)\dd \textcolor{blue}{u}
  \right)Z_m(0).
\]

It is enough to consider indices for which the corresponding Coxeter
eigenspace is nonzero. Such indices are Coxeter exponents; hence
\(2\leq m\leq h-1\) whenever \(m\neq1\). For
\(0<\vartheta\leq2/h\),
\begin{align*}
&\cos\!\left(\pi\left(\vartheta-\frac2h\right)\right)
-\cos\!\left(\pi\left(\vartheta-\frac{2m}{h}\right)\right)\\
&\qquad
=-2\sin\!\left(\pi\left(\vartheta-\frac{m+1}{h}\right)\right)
  \sin\!\left(\pi\frac{m-1}{h}\right)>0.
\end{align*}
Since there are only finitely many Coxeter exponents, compactness of
\([\textcolor{blue}{\underline{\vartheta}},2/h]\) gives a constant \(c>0\) such that the preceding
difference is at least \(c\), uniformly in \(m\neq1\). This uses only the
Coxeter exponents of \(Q\) and applies without change to the folded root
systems.

By \cref{prop:Gepmode}, \(Z_1(0)\neq0\), and the above solution formula shows that \(Z_1(t)\neq0\) for every finite
\(t\). If \(Z_m(0)=0\), then \(Z_m(t)=0\) and the assertion is immediate.
Otherwise,
\[
  \frac{\dd}{\dd t}
  \log\frac{\norm{Z_m(t)}}{\norm{Z_1(t)}}
  =
  \cos\!\left(\pi\left(\vartheta_t-\frac{2m}{h}\right)\right)
  -
  \cos\!\left(\pi\left(\vartheta_t-\frac2h\right)\right)
  \leq-c.
\]
Integration from \(0\) to \(t\) proves the claim.
\end{proof}

\begin{remark}\label{rem:spectral}
The estimate is invariant under multiplication of the central charge by a
nonzero scalar. It therefore gives exponential convergence in the projective
central-charge space. The constant is uniform whenever \(\vartheta\) has a
fixed positive lower bound, but it may degenerate near the boundary
\(\vartheta=0\).
\end{remark}

\begin{proposition}\label{prop:Gepconv}
For every trajectory solving \cref{eq:balance}, one has
\[
    \lim_{t\to\infty} [\sigma_t] = [\sigma_G]
\]
in $\ToSt(Q)/\C$, and the convergence of the normalized central charges is exponential. In particular,
\[
\lim_{t\to\infty}\gldim(\sigma_t) = 1-\frac{2}{h}.
\]
\end{proposition}

\begin{proof}
For this trajectory take \(x=\sigma_0\) in \eqref{eq:first-scalar}, so \(\Pi_1\widehat Z_t=(\Pi_1Z_t)/l_t=Z_G\). For each \(m\ne1\), \cref{prop:expconv} gives
\[
\norm{\Pi_m\widehat Z_t}
=\norm{Z_G}\frac{\norm{Z_m(t)}}{\norm{Z_1(t)}}
\leq \e^{-ct}\norm{\Pi_m\widehat Z_0}.
\]
Summing over the nonzero Coxeter eigenspaces gives
\begin{equation}\label{eq:normconv}
	\norm{\widehat Z_t-Z_G}
	\leq \e^{-ct}\sum_{m\ne1}\norm{\Pi_m\widehat Z_0}.
\end{equation}
By \cref{prop:slice}, the point \(q_0^{-1}([\sigma_t])\) on the normalized
	section \(S_G^0\) has central charge \(\widehat Z_t/\widehat Z_t(R_0)\).
Since \(Z_G(R_0)=1\), this central charge also tends exponentially to
\(Z_G\). The phase of \(R_0\) is zero on \(S_G^0\), so the convergence in
central-charge coordinates gives convergence in \(S_G^0\) by
\cref{eq:QZbiholo,prop:slice}. Thus \([\sigma_t]\to[\sigma_G]\).
The limit of \(\gldim(\sigma_t)\) follows from continuity and
\cref{eq:Gepmin}.
\end{proof}

\subsection{Strong deformation retraction}\label{sec:SDR}
We now strengthen the projective convergence established in the previous subsection to convergence of the original balancing flow. The key point is that the logarithmic derivative of the first Coxeter component is absolutely integrable along every trajectory, locally uniformly in the initial condition.

\begin{proposition}\label{prop:SDR}
	The balancing flow on $\ToSt(Q)$ extends continuously
	at infinite time to a $\C$-equivariant strong deformation
	retraction onto the Gepner orbit $\C\cdot\sigma_G$.
	Consequently, the induced flow on $\ToSt(Q)/\C$
	extends to a strong deformation retraction onto
	the single point $[\sigma_G]$.
\end{proposition}
\begin{proof}
	Let \[p:\ToSt(Q)\to X\colon=\ToSt(Q)/[2]\] be the covering map,
	and denote the induced flow on \(X\) by \(\Phi_t^X\).
	We use the local edge coordinates on \(X\) from \cref{eq:QZbiholo}.
For \(x\in X\), write
	\(\vartheta_t(x)=\vartheta(\Phi_t^X(x))\).
	
	Fix a nonempty compact set \(K\subset X\). Set
	\[
	\vartheta_K=\min_{x\in K}\vartheta_0(x)>0 \quad \text{and} \quad
	M_K=\max_{x\in K}\sum_{m\ne1}\|\Pi_m\widehat Z_0(x)\|.
	\]
	The maximum is finite by continuity.  
	By compactness of $K$ and continuity of $\vartheta$,
	the number
	\[
	\vartheta_K
	=1-\max_{x\in K}\gldim(x)>0
	\]
	provides a uniform positive lower bound for the
	initial slack on $K$.
	By monotonicity, this lower bound persists along
	every trajectory starting in $K$.
	Since
	\(\vartheta_t(x)\ge\vartheta_K\) for \(x\in K\) and \(t\ge0\)
	by \cref{prop:localflow}, we may take the decay rate \(c_K>0\)
	in \cref{prop:expconv} corresponding to the lower bound
	\(\vartheta_K\). Thus \cref{eq:normconv} gives
	\begin{equation}\label{eq:unifconv}
		\sup_{x\in K}\|\widehat Z_t(x)-Z_G\|
		\le M_K\e^{-c_Kt}
		\qquad (t\ge0).
	\end{equation}
	
	It remains to control the scalar factor \(l_t(x)\).
	Recall that \(\Pi_1Z=\ell(Z)Z_G\) and
	\(\tau^*Z_G=\e^{-2\pi\ii/h}Z_G\), where \(\tau^*Z=Z\circ\tau\).
	Applying \(\Pi_1\) to the balancing equation
	\[
\dot Z_t(x)=\e^{\ii\pi\vartheta_t(x)}\tau^*Z_t(x)-Z_t(x)
	\]
	from \cref{eq:balance}, and using \(\Pi_1\tau^*=\tau^*\Pi_1\), gives
\begin{equation}\label{eq:first-scalar-ode}
	\dot l_t(x)=b_t(x)l_t(x)
\end{equation}
    for \(	b_t(x)=\e^{\ii\pi(\vartheta_t(x)-2/h)}-1\).
	Choose a neighbourhood of \(Z_G\) in local edge coordinates
	on which \(\vartheta\) has Lipschitz constant \(L\), as in the
	proof of \cref{prop:localflow}. By \cref{eq:unifconv},
	\(\widehat Z_t(x)\) lies in this neighbourhood for all \(x\in K\)
	once \(t\) is sufficiently large. Since \(\vartheta\) is invariant
	under nonzero scalar multiplication and \(\vartheta(Z_G)=2/h\),
	we obtain
	\[
	|b_t(x)|
	\le \pi|\vartheta_t(x)-2/h|
	= \pi|\vartheta(\widehat Z_t(x))-\vartheta(Z_G)|
	\le \pi L M_K\e^{-c_Kt}.
	\]
	Hence \(\int_0^\infty b_u(x)\,\mathrm du\) converges absolutely
	and uniformly for \(x\in K\). Solving the scalar equation \eqref{eq:first-scalar-ode} gives
	\[
   l_t(x)=l_0(x)\exp\!\left(\int_0^t b_u(x)\,\mathrm du\right)
	\longrightarrow
	l_\infty(x):=
    l_0(x)\exp\!\left(\int_0^\infty b_u(x)\,\mathrm du\right)
	\ne0
	\]
	uniformly on \(K\). Combining this with \cref{eq:unifconv} yields
	\[
	Z_t(x)=l_t(x)\widehat Z_t(x)\longrightarrow l_\infty(x)Z_G
	\]
	uniformly on \(K\). Since \(X\) is locally compact and \(K\) was
	arbitrary, this convergence is locally uniform in the initial value.
	
	In the local edge coordinates on \(X\), define $H_X\colon X\times [0,1]\to X$ by
	\[
	H_X(x,s)=
	\begin{cases}
		\Phi^X_{s/(1-s)}(x), & 0\le s<1,\\[2pt]
		l_\infty(x)Z_G,      & s=1.
	\end{cases}
	\]
	Local uniform convergence gives joint continuity at \(s=1\),
	and \cref{cor:globalflow} gives continuity for \(s<1\).
	Every point of \(\C^*Z_G\) is fixed throughout the homotopy,
	since the balancing vector field vanishes there.
	
	Lift \(H_X\circ(p\times\id_{[0,1]})\) through \(p\), with initial
	map \(\id_{\ToSt(Q)}\), and denote the lift by 
	\[H\colon \ToSt(Q)\times [0,1]\to \ToSt(Q),\]
	i.e. $p\circ H=H_X\circ(p\times\id_{[0,1]})$.
	For \(s<1\), uniqueness of path lifting identifies \(H(\sigma,s)\)
	with the original balancing flow at time \(s/(1-s)\).
	At \(s=1\), its image lies in \(p^{-1}(\C^*Z_G)=\C\cdot\sigma_G\).
	If \(\sigma\) belongs to this orbit, its projected path is constant,
	so its lift starting at \(\sigma\) is also constant. Thus \(H\)
	is a strong deformation retraction onto \(\C\cdot\sigma_G\).
	
	Finally, the original flow is \(\C\)-equivariant by
	\cref{cor:globalflow}. Taking \(s\to1\) in
	\(H(w\cdot\sigma,s)=w\cdot H(\sigma,s)\) gives equivariance at
	the endpoint as well. Hence \(H\) descends to the asserted strong
	deformation retraction of \(\ToSt(Q)/\C\) onto \([\sigma_G]\).
	\end{proof}


\begin{thebibliography}{99999999}

\newcommand{\au}[1]{\textrm{#1},}
\newcommand{\ti}[1]{\textrm{#1},}
\newcommand{\jo}[1]{\textit{#1}}
\newcommand{\vo}[1]{\textbf{#1}}
\newcommand{\yr}[1]{(#1)}
\newcommand{\pp}[2]{#1--#2.}
\newcommand{\arxiv}[1]{\href{http://arxiv.org/abs/#1}{arXiv:#1}}

\bibitem[BB]{BB}
\au{A. Bayer and T. Bridgeland}
\ti{Derived automorphism groups of K3 surfaces of Picard rank 1}
\jo{Duke Math. J.} \vo{166} \yr{2017}, no. 1, \pp{75}{124}
(\arxiv{1310.8266})

\bibitem[Bri]{Bri}
\au{T. Bridgeland}
\ti{Stability conditions on triangulated categories}
\jo{Ann. of Math. (2)} \vo{166} \yr{2007}, no. 2, \pp{317}{345}
(\arxiv{math/0212237})

\bibitem[BS]{BS}
\au{T. Bridgeland and I. Smith}
\ti{Quadratic differentials as stability conditions}
\jo{Publ. Math. IH\'ES} \vo{121} \yr{2015} \pp{155}{278}

\bibitem[BR]{BR}
\au{T. Bridgeland and H. Ruddat}
\ti{Clusters, twistors and stability conditions I}
\arxiv{2505.03433}, 2025.



\bibitem[CQ]{CQ}
\au{W. Chang and Y. Qiu}
\ti{Frobenius morphisms and stability conditions}
	\jo{Publ. Res. Inst. Math. Sci.} \vo{60} \yr{2024}, no. 2, \pp{271}{303}
(\arxiv{1210.0243})


\bibitem[CHQY]{CHQY}
\au{D. Chen, J. Huang, Y. Qiu, and F. Yu}
\ti{Non-asphericity of strata of genus-one differentials and stability spaces}
\arxiv{2606.24135}, 2026.

\bibitem[Cla]{Cla}
\au{F.~H. Clarke}
\ti{Optimization and Nonsmooth Analysis}
\jo{2nd ed., Classics in Applied Mathematics, vol.~5, SIAM, Philadelphia}
\yr{1990}.

\bibitem[CQZ]{CQZ}
\au{W. Chang, Y. Qiu, and X. Zhang}
\ti{Geometric model for module categories of Dynkin quivers via hearts of total stability conditions}
\jo{J. Algebra} \vo{638} \yr{2024} \pp{57}{89}
(\arxiv{2208.00073})

\bibitem[Dan]{Dan}
\au{J.~M. Danskin}
\ti{The theory of max-min, with applications}
\jo{SIAM J. Appl. Math.} \vo{14} \yr{1966} \pp{641}{664}

\bibitem[Dou]{Dou}
\au{M. R. Douglas}
\ti{D-branes, categories and \(N=1\) supersymmetry}
\jo{J. Math. Phys.} \vo{42} \yr{2001} \pp{2818}{2843}

\bibitem[Dur]{Dur}
\au{P. Duren}
\ti{Harmonic Mappings in the Plane}
\jo{Cambridge Tracts in Mathematics, vol. 156, Cambridge University Press}
\yr{2004}.

\bibitem[FLLQ]{FLLQ}
\au{Y.-W. Fan, C. Li, W. Liu and Y. Qiu}
\ti{Contractibility of space of stability conditions on the projective plane
via global dimension function}
\jo{Math. Res. Lett.} \vo{30} \yr{2023}, no. 1, \pp{51}{87}
(\arxiv{2001.11984})



\bibitem[GL]{GL}
\au{M.~Geck and A.~Lang}
\ti{Canonical structure constants for simple Lie algebras}
\jo{Beitr. Algebra Geom.} \vo{66} \yr{2025}, \pp{757}{774}
(\arxiv{2404.07652})

\bibitem[HKK]{HKK}
\au{F. Haiden, L. Katzarkov, and M. Kontsevich}
\ti{Flat surfaces and stability structures}
\jo{Publ. Math. IH\'ES} \vo{126} \yr{2017} \pp{247}{318}
(\arxiv{1409.8611})

\bibitem[HMS]{HMS} \au{D. Huybrechts, E. Macrì and P. Stellari}
\ti{Stability conditions for generic K3 categories}
\jo{Compos. Math.} \vo{144} \yr{2008}, no. 1, \pp{134}{162}
(\arxiv{math/0608430})

\bibitem[Hum]{Hum}
\au{J. E. Humphreys}
\ti{Reflection Groups and Coxeter Groups}
\jo{Cambridge Studies in Advanced Mathematics, vol. 29, Cambridge University Press}
\yr{1990}.

\bibitem[IQ]{IQ}
\au{A. Ikeda and Y. Qiu}
\ti{\(q\)-stability conditions on Calabi--Yau-\(\mathbb X\) categories}
\jo{Compos. Math.} \vo{159} \yr{2023} \pp{1347}{1386}
(\arxiv{1807.00469})

\bibitem[KST]{KST}
\au{H. Kajiura, K. Saito, and A. Takahashi}
\ti{Matrix factorizations and representations of quivers II: Type ADE case}
\jo{Adv. Math.} \vo{211} \yr{2007} \pp{327}{362}
(\arxiv{math/0511155})

\bibitem[KOT]{KOT}
\au{K. Kikuta, G. Ouchi, and A. Takahashi}
\ti{Serre dimension and stability conditions}
\jo{Math. Z.} \vo{299}, no.~1-2, \yr{2021} \pp{997}{1013}
(\arxiv{1907.10981})

\bibitem[KQ]{KQ}
\au{A.~King and Y.~Qiu}
\ti{Cluster exchange groupoids and framed quadratic differentials}
\jo{Invent. Math.} \vo{220} \yr{2020} \pp{479}{523}
(\arxiv{1805.00030})

\bibitem[KS]{KS}
\au{M. Kontsevich and Y. Soibelman}
\ti{Stability structures, motivic Donaldson-Thomas invariants and cluster transformations}
\arxiv{0811.2435}, 2008.

\bibitem[Lew]{Lew}
\au{H. Lewy}
\ti{On the non-vanishing of the Jacobian in certain one-to-one mappings}
\jo{Bull. Amer. Math. Soc.} \vo{42} \yr{1936} \pp{689}{692}

\bibitem[LMPSZ]{LMPSZ}
\au{C. Li, E. Macrì, A. Perry, P. Stellari and X. Zhao}
\ti{Stability conditions on products of curves and Hilbert schemes of surfaces}
\jo{Geom. Topol.} \vo{30} \yr{2026}, \pp{3485}{3512}
	(\arxiv{2512.14207})

\bibitem[LP]{LP}
\au{G. Lumer and R. S. Phillips}
\ti{Dissipative operators in a Banach space}
\jo{Pacific J. Math.} \vo{11} \yr{1961} \pp{679}{698}

\bibitem[Qiu1]{Qiu1}
\au{Y. Qiu}
\ti{Stability conditions and quantum dilogarithm identities for Dynkin quivers}
\jo{Adv. Math.} \vo{269} \yr{2015} \pp{220}{264}
(\arxiv{1111.1010})

\bibitem[Qiu2]{Qiu2}
\au{Y. Qiu}
\ti{Global dimension function on stability conditions and Gepner equations}
\jo{Math. Z.} \vo{303} \yr{2023}, Art. 11.
(\arxiv{1807.00010})

\bibitem[Qiu3]{Qiu3}
\au{Y. Qiu}
\ti{Contractible flow of stability conditions via global dimension function}
\jo{J. Differential Geom.} \vo{129}, no.~2, \yr{2025} \pp{491}{521}
(\arxiv{2008.00282})

\bibitem[Qiu4]{Qiu4}
\au{Y. Qiu}
\href{https://ubw-q.github.io/Balancing-flow.html}{Balancing flow, interactive visualization.}

\bibitem[QW]{QW}
\au{Y. Qiu and J. Woolf}
\ti{Contractible stability spaces and faithful braid group actions}
\jo{Geom. Topol.} \vo{22} \yr{2018} \pp{3701}{3760}
(\arxiv{1407.5986})

\bibitem[QZ]{QZ}
\au{Y. Qiu and X. Zhang}
\ti{Geometric classification of total stability conditions}
\jo{Math. Z.} \vo{309} \yr{2025}, no. 4, Art. 58.
(\arxiv{2202.00092})

\bibitem[Tod14]{Tod14}
\au{Y. Toda}
\ti{Gepner type stability conditions on graded matrix factorizations}
\jo{Algebr. Geom.} \vo{1} \yr{2014}, no. 5, \pp{613}{665}
(\arxiv{1302.6293})

\bibitem[Wal]{Wal}
\au{W. Walter}
\ti{Ordinary Differential Equations}
\jo{Graduate Texts in Mathematics, vol.~182, Springer, New York}
\yr{1998}.

\end{thebibliography}
\end{document}